\documentclass[11pt,a4paper]{article}

\usepackage[a4paper,left=2.5cm,right=2.5cm,top=2.5cm,bottom=2.5cm]{geometry}
\usepackage[utf8]{inputenc}
\usepackage[T1]{fontenc}
\usepackage{amsmath,amssymb,amsthm}
\usepackage{array}
\usepackage{booktabs}
\usepackage[colorlinks=true,linkcolor=blue,citecolor=blue,urlcolor=blue]{hyperref}

\providecommand{\doi}[1]{doi:\href{https://doi.org/#1}{#1}}

\newtheorem{theorem}{Theorem}
\newtheorem{lemma}{Lemma}
\newtheorem{proposition}{Proposition}
\newtheorem{corollary}{Corollary}

\begin{document}


\begin{center}
{\Large\bfseries Strongly clear rings and strongly clear matrices over local rings and integral domains}
\end{center}

\vskip 0.3cm

\centerline{{\large Oleh Romaniv$^{1}$, \; Andrij Sagan$^{1}$}}

\vskip 0.25cm

\centerline{\footnotesize{$^{1}$Ivan Franko National University of Lviv, 1 Universytetska St., Lviv, 79000, Ukraine}}
\centerline{\footnotesize{oleh.romaniv@lnu.edu.ua, \; andrii.sahan@lnu.edu.ua}}

\vskip 0.4cm

\begin{center}
\footnotesize{Short running title: \textit{Strongly clear rings and matrices}}
\end{center}

\vskip 0.4cm

{\footnotesize
\noindent\textbf{Abstract.} \textit{In this paper, we develop the theory of strongly clear elements and strongly clear matrices over local rings, semilocal rings, and commutative integral domains. Recall that an element of an associative ring with identity is called clear, or generalized clean, if it is the sum of a unit-regular element and a unit. Requiring the summands to commute splits this notion in the noncommutative setting into two genuinely distinct classes: elements that are strongly clear in the sense of unit-regularity, and elements that are strongly clear in the sense of strong regularity, where the regular summand admits a group inverse. We show that the latter class coincides precisely with the class of elements expressible as a sum of a unit and a product of an idempotent with a unit such that all three elements pairwise commute, as well as with products of a commuting unit and a strongly clean element. A complete system of explicit matrix witnesses is constructed to separate strongly clean, strongly two-good, strongly clear in the sense of strong regularity, strongly clear in the sense of unit-regularity, and ordinary clear elements. For commutative rings, we establish a Pierce decomposition criterion and a Pierce sheaf stalk characterization over the Stone space of the Boolean ring of idempotents, leading to a complete description of commutative semilocal strongly clear rings. Over commutative semilocal rings, and in particular commutative local rings, we prove a sharp dichotomy for full matrix rings and upper triangular matrix rings of arbitrary order: whenever no residue field is isomorphic to the field of two elements, these matrix rings are strongly two-good and therefore strongly clear in the sense of strong regularity; conversely, over a local ring with residue field of two elements, both strongly clear properties on two-by-two matrices coincide with strong cleanness, whereas matrix rings of order at least two over the localization of the integers at two are never strongly clear. Furthermore, we obtain a central-unit criterion over noncommutative local rings, an operator Sylvester equation criterion for two-by-two upper triangular matrices over arbitrary rings, spectral and diagonal characterizations over commutative integral domains, and a proof that the inclusion between the two strongly clear matrix classes is strict over the integers and over polynomial rings over arbitrary fields.}

\vspace{1.2ex}
\noindent\textbf{Keywords:} \textit{strongly clear ring, strongly clear matrix, G-clean ring, unit-regular element, strongly regular element, strongly 2-good matrix, local ring, principal ideal domain, B\'ezout domain, elementary divisor ring.}

\vspace{1ex}
\noindent\textbf{2020 Mathematics Subject Classification:} 13F99, 15B33, 16E50, 16S50, 16U99, 19B10.
}

\vspace{1.5ex}

\section{Introduction and axiomatics of strongly clear elements}

Throughout this paper, $R$ denotes an associative ring with identity $1 \neq 0$, $U(R)$ its group of units, $E(R)$ its set of idempotents, $Z(R)$ its center, and $J(R)$ its Jacobson radical. For an element $a \in R$, we denote by $\mathrm{comm}(a) := \{x \in R \mid xa = ax\}$ and $\mathrm{comm}^2(a) := \{x \in R \mid xy = yx \;\forall y \in \mathrm{comm}(a)\}$ its commutant and double commutant, respectively.

Recall that an element $r \in R$ is called {\it unit-regular} (written $r \in \mathrm{U}_{\mathrm{reg}}(R)$) if $r = rvr$ for some $v \in U(R)$; equivalently, $r = eu$ (or $r = uf$) for some idempotents $e, f \in E(R)$ and $u \in U(R)$~\cite{Ehr76, ZDR21}. The subset of {\it strongly regular} (or {\it group-invertible}) elements $\mathrm{S}_{\mathrm{reg}}(R) := \{r \in R \mid r \in r^2 R \cap R r^2\}$ consists precisely of those elements possessing a {\it group inverse} $r^{\#} \in R$ satisfying $r^2 r^{\#} = r$, $r r^{\#} = r^{\#} r$, and $r^{\#} r r^{\#} = r^{\#}$. Indeed, if $r = r^2 x = y r^2$, then $yr = yr^2 x = rx$, and a direct check shows that $r^{\#} := yrx$ is a group inverse of $r$; conversely, the existence of $r^{\#}$ yields $r = r^2 r^{\#} = r^{\#} r^2 \in r^2 R \cap R r^2$. Clearly, $E(R) \cup U(R) \cup \{0\} \subseteq \mathrm{S}_{\mathrm{reg}}(R) \subseteq \mathrm{U}_{\mathrm{reg}}(R)$.

An element $a \in R$ is called {\it clear} (or {\it G-clean}~\cite{ZT05, CKZ21}, or {\it unit-clean}~\cite{BS26}) if $a = r + u$ for some $r \in \mathrm{U}_{\mathrm{reg}}(R)$ and $u \in U(R)$~\cite{ZDR21}. In noncommutative rings, the natural commuting strengthening of this concept splits into two genuinely distinct notions.

Let $R$ be an associative ring with identity and let $a \in R$. An element $a$ is called {\it strongly clear in the sense of unit-regularity} (written $a \in \mathrm{SClear}_{\mathrm{ur}}(R)$) if there exist $r \in \mathrm{U}_{\mathrm{reg}}(R)$ and $u \in U(R)$ such that $a = r + u$ and $ru = ur$. An element $a$ is called {\it strongly clear in the sense of strong regularity} (written $a \in \mathrm{SClear}_{\mathrm{sr}}(R)$) if there exist $r \in \mathrm{S}_{\mathrm{reg}}(R)$ and $v \in U(R)$ such that $a = r + v$ and $rv = vr$. A ring $R$ is called {\it strongly clear} in the corresponding sense if $\mathrm{SClear}_{\mathrm{ur}}(R) = R$ (respectively, $\mathrm{SClear}_{\mathrm{sr}}(R) = R$).

Recall also that an element $a \in R$ is called {\it strongly clean}~\cite{Nic99} if $a = e + v$ for some $e \in E(R)$ and $v \in U(R)$ with $ev = ve$, and {\it strongly $2$-good} (in the sense of Tang--Zhou and Siddique~\cite{TZ13, Sid19}) if $a = u + v$ for some $u, v \in U(R)$ with $uv = vu$. The following theorem simultaneously records the identity $\mathrm{S}_{\mathrm{reg}}(R) = \{eu \mid e \in E(R),\; u \in U(R),\; eu = ue\}$ and unifies $\mathrm{SClear}_{\mathrm{sr}}(R)$ with pairwise commuting unit-clean and multiplicative G-clean decompositions.

\begin{theorem}\label{thm:sclear-equiv}
{\sl For any element $a$ of an associative ring $R$ with identity, the following conditions are equivalent:
\begin{itemize}
\item[1)] $a \in \mathrm{SClear}_{\mathrm{sr}}(R)$, that is, $a = r + v$ with $r \in \mathrm{S}_{\mathrm{reg}}(R)$, $v \in U(R)$, and $rv = vr$;
    \item[2)] there exist an idempotent $e \in E(R)$ and units $u, v \in U(R)$ that pairwise commute \textup{(}$eu = ue$, $ev = ve$, $uv = vu$\textup{)} such that $a = eu + v$;
\item[3)] there exist an idempotent $e \in E(R)$ and units $w, u' \in U(R)$ that pairwise commute such that $a = w(e + u')$ \textup{(}that is, $a$ is the product of a commuting unit and a strongly clean element $e + u'$\textup{)}.
\end{itemize}}
\end{theorem}
\begin{proof}[Proof]
$2) \Rightarrow 1)$: If $e, u, v$ pairwise commute, then $r := eu$ satisfies $r = e u^2 u^{-1} = r^2 u^{-1} = u^{-1} r^2 \in \mathrm{S}_{\mathrm{reg}}(R)$ and $rv = euv = veu = vr$.

$1) \Rightarrow 2)$: Let $a = r + v$ with $r \in \mathrm{S}_{\mathrm{reg}}(R)$, $v \in U(R)$, and $rv = vr$, and let $r^{\#}$ be the group inverse of $r$. We first show that $r^{\#} \in \mathrm{comm}^2(r)$. For any $y \in \mathrm{comm}(r)$, we have $r = r^2 r^{\#} = r^{\#} r^2$ and $(1 - r r^{\#})r = r(1 - r r^{\#}) = 0$, whence
\[
r^{\#} y (1 - r r^{\#}) = (r^{\#})^2 r y (1 - r r^{\#}) = (r^{\#})^2 y r (1 - r r^{\#}) = 0,
\]
so $r^{\#} y = r^{\#} y r r^{\#}$. Symmetrically, $(1 - r r^{\#}) y r^{\#} = (1 - r r^{\#}) y r (r^{\#})^2 = (1 - r r^{\#}) r y (r^{\#})^2 = 0$, so $y r^{\#} = r r^{\#} y r^{\#}$. Combining these identities with $yr = ry$, we obtain
\[
r^{\#} y = r^{\#} (yr) r^{\#} = r^{\#} (ry) r^{\#} = r r^{\#} y r^{\#} = y r^{\#}.\]
Set $e := r r^{\#} = r^{\#} r \in E(R)$ and $u := r + (1 - e)$. Since $r(1 - e) = 0$ and $(1 - e)r^{\#} = 0$, we have
\[u\bigl(r^{\#} + (1 - e)\bigr) = \bigl(r + (1 - e)\bigr)\bigl(r^{\#} + (1 - e)\bigr) = e + (1 - e) = 1 = \bigl(r^{\#} + (1 - e)\bigr)u,
\]
so $u \in U(R)$, $eu = (r + 1 - e)e = re = r = ue$, and both $e$ and $u$ belong to $\mathrm{comm}^2(r)$. Because $v \in \mathrm{comm}(r)$, the elements $e, u, v$ pairwise commute and $eu + v = r + v = a$.

$2) \Leftrightarrow 3)$: This follows immediately from the reciprocal substitutions $w = u$, $u' = u^{-1}v$ (for $2) \Rightarrow 3)$) and $u = w$, $v = wu'$ (for $3) \Rightarrow 2)$), since pairwise commutativity is preserved under taking inverses and multiplying.
\end{proof}

Theorem~\ref{thm:sclear-equiv} immediately yields the chain of inclusions
\[(\text{strongly clean}) \cup (\text{strongly } 2\text{-good}) \subseteq \mathrm{SClear}_{\mathrm{sr}}(R) \subseteq \mathrm{SClear}_{\mathrm{ur}}(R) \subseteq \mathrm{Clear}(R).\]
Tables~\ref{tab:hierarchy} and~\ref{tab:witnesses} summarize this hierarchy and its strictness; complete proofs of all matrix counterexamples are given in Sections~3--5.

\begin{table}[ht]
\centering
\caption{Taxonomy of commuting generalizations of clean and clear elements.}\label{tab:hierarchy}
\begin{tabular}{@{}>{\raggedright\arraybackslash}p{3.0cm} >{\raggedright\arraybackslash}p{4.3cm} >{\raggedright\arraybackslash}p{3.2cm} >{\raggedright\arraybackslash}p{3.2cm}@{}}
\toprule
Element class in $R$ & Decomposition formula & Commutativity condition & Position in hierarchy \\
\midrule
Strongly clean~\cite{Nic99} & $a = e + v$, $e \in E(R)$, $v \in U(R)$ & $ev = ve$ & $\subseteq \mathrm{SClear}_{\mathrm{sr}}(R)$ \\
Strongly $2$-good~\cite{TZ13} & $a = u + v$, $u, v \in U(R)$ & $uv = vu$ & $\subseteq \mathrm{SClear}_{\mathrm{sr}}(R)$ \\
$\mathrm{SClear}_{\mathrm{sr}}(R)$ & $a = r + v = eu + v$, $r \in \mathrm{S}_{\mathrm{reg}}(R)$ & $eu = ue$, $ev = ve$, $uv = vu$ & Contains the two above \\
$\mathrm{SClear}_{\mathrm{ur}}(R)$ & $a = r + v$, $r \in \mathrm{U}_{\mathrm{reg}}(R)$, $v \in U(R)$ & $rv = vr$ & $\supseteq \mathrm{SClear}_{\mathrm{sr}}(R)$ \\
Clear / G-clean~\cite{ZDR21, ZT05} & $a = r + v = w(e + u')$, $r \in \mathrm{U}_{\mathrm{reg}}(R)$ & None required & $\supseteq \mathrm{SClear}_{\mathrm{ur}}(R)$ \\
$2$-good & $a = u + v$, $u, v \in U(R)$ & None required & $\subseteq \mathrm{Clear}(R)$ \\
\bottomrule
\end{tabular}
\end{table}

\begin{table}[ht]
\centering
\caption{Explicit witnesses separating all classes in the hierarchy.}\label{tab:witnesses}
\begin{tabular}{@{}>{\raggedright\arraybackslash}p{3.4cm} >{\raggedright\arraybackslash}p{4.4cm} >{\raggedright\arraybackslash}p{5.9cm}@{}}
\toprule
Non-implication & Witness / ambient ring & Mechanism of separation \\
\midrule
$\mathrm{SClear}_{\mathrm{sr}} \not\Rightarrow \text{SClean}$ & $6 \in \mathbb{Z}_{(3)} \cap \mathbb{Z}_{(5)}$; $A_2 = \left(\begin{smallmatrix} 0 & -3 \\ 1 & 1 \end{smallmatrix}\right) \in M_2(\mathbb{Z}_{(3)})$ & $6 = 2 + 4$ and $A_2 = -I_2 + (A_2 + I_2)$ are strongly $2$-good, yet $6, 5 \notin U$; $\det A_2 = \det(I_2 - A_2) = 3 \notin U$ and $t^2 - t + 3$ is irreducible over $\mathbb{Q}$ \\
$\mathrm{SClear}_{\mathrm{sr}} \not\Rightarrow \text{Strongly } 2\text{-good}$ & $1 \in \mathbb{Z}_{(2)}$; $I_2 \in T_2(\mathbb{Z}_4)$ & A homomorphism onto $\mathbb{F}_2$ (via the $(1,1)$-entry mod~$2$ in $T_2(\mathbb{Z}_4)$) sends every sum of two units to $0 \neq 1$ \\
$\mathrm{SClear}_{\mathrm{sr}} \not\Rightarrow (\mathrm{SClean} \cup \text{S2-good})$ & $(1, 6) \in \mathbb{Z}_{(2)} \times (\mathbb{Z}_{(3)} \cap \mathbb{Z}_{(5)})$; $\mathrm{diag}(1, 3, 3) \in M_3(\mathbb{Z})$ & The $1$-block is not $2$-good in $\mathrm{comm}(A) = \mathbb{Z} \times M_2(\mathbb{Z})$, while $3I_2$ is not clean in $M_2(\mathbb{Z})$ ($\det(3I_2 - E) \in \{9, 6, 4\}$) \\
$\mathrm{SClear}_{\mathrm{ur}} \not\Rightarrow \mathrm{SClear}_{\mathrm{sr}}$ & $A_4 = \left(\begin{smallmatrix} 3 & 1 \\ 0 & 1 \end{smallmatrix}\right) \in M_2(\mathbb{Z})$ & $A_4 = \left(\begin{smallmatrix} 2 & 1 \\ 0 & 0 \end{smallmatrix}\right) + I_2 \in \mathrm{SClear}_{\mathrm{ur}}$, yet $\mathrm{comm}(A_4) = \mathbb{Z}[A_4]$ has no $r' \in \mathrm{S}_{\mathrm{reg}}$ with $A_4 - r' \in \mathrm{GL}_2(\mathbb{Z})$ \\
$\mathrm{Clear} \cap 2\text{-good} \not\Rightarrow \mathrm{SClear}_{\mathrm{ur}}$ & $A_1 = \left(\begin{smallmatrix} 0 & -2 \\ 1 & 1 \end{smallmatrix}\right) \in M_2(\mathbb{Z}),\; M_2(\mathbb{Z}_{(2)})$ & $A_1 = \left(\begin{smallmatrix} 1 & -1 \\ 0 & 1 \end{smallmatrix}\right) + \left(\begin{smallmatrix} -1 & -1 \\ 1 & 0 \end{smallmatrix}\right)$ is $2$-good, but $\mathbb{Q}[A_1]$ is a field with an $\mathbb{F}_2$-obstruction \\
$\mathrm{Clear}(T_2) \not\Rightarrow \mathrm{SClear}_{\mathrm{ur}}(T_2)$ & $A_6 = \left(\begin{smallmatrix} 1 & 1 \\ 0 & -2 \end{smallmatrix}\right) \in T_2(\mathbb{Z})$ & $\left(\begin{smallmatrix} 0 & 0 \\ 0 & -1 \end{smallmatrix}\right) + \left(\begin{smallmatrix} 1 & 1 \\ 0 & -1 \end{smallmatrix}\right)$ is clear, but the Sylvester equation $3y = 1$ has no solution in $\mathbb{Z}$ \\
\bottomrule
\end{tabular}
\end{table}

\section{General ring theory: Pierce criterion, abelian rings, and hereditary properties}

For any {\it commutative} ring $R$, commutativity holds automatically, so $\mathrm{SClear}_{\mathrm{sr}}(R) = \mathrm{SClear}_{\mathrm{ur}}(R) = \mathrm{Clear}(R)$, and the Boolean ring of idempotents $B(R) := E(R)$ (with operations $e \oplus f = e + f - 2ef$ and $ef$) governs a Pierce decomposition and sheaf characterization. (For $e = 0$ or $e = 1$, we adopt the standard convention $0 \in U(\{0\})$ for the zero ring.)

\begin{theorem}\label{thm:pierce}
{\sl In a commutative ring $R$, an element $a$ is \textup{(}strongly\textup{)} clear if and only if there exists an idempotent $e \in E(R)$ such that $ae \in U(eR) + U(eR)$ and $a(1 - e) \in U((1 - e)R)$. In particular, if $R$ is connected \textup{(}$E(R) = \{0, 1\}$\textup{)}, then $\mathrm{SClear}(R) = U(R) \cup (U(R) + U(R))$. Moreover, a commutative ring $R$ is strongly clear if and only if every stalk $R_x = R/\mathfrak{m}_x R$ of its Pierce sheaf over the Stone space $X = \mathrm{Spec}(B(R))$ satisfies $R_x = U(R_x) \cup (U(R_x) + U(R_x))$.}
\end{theorem}
\begin{proof}[Proof]
If $a = eu + v$ with $e \in E(R)$ and $u, v \in U(R)$, then $ae = eu + ev \in U(eR) + U(eR)$ in $eR$, and $a(1 - e) = v(1 - e) \in U((1 - e)R)$ in $(1 - e)R$. Conversely, if $ae = u_1 + v_1$ ($u_1, v_1 \in U(eR)$) and $a(1 - e) = v_2 \in U((1 - e)R)$, then $u := u_1 + (1 - e) \in U(R)$, $v := v_1 + v_2 \in U(R)$, and $eu + v = u_1 + v_1 + v_2 = a$. When $E(R) = \{0, 1\}$, taking $e = 0$ gives $a \in U(R)$ while $e = 1$ gives $a \in U(R) + U(R)$.

For the Pierce sheaf over the compact totally disconnected space $X = \mathrm{Spec}(B(R))$: if $R$ is strongly clear, then each stalk $R_x = R/\mathfrak{m}_x R$ is a homomorphic image of $R$ and hence strongly clear, and since $B(R_x) = \{0, 1\}$ (a stalk at a maximal ideal of $B(R)$ has no non-trivial idempotents), we have $R_x = U(R_x) \cup (U(R_x) + U(R_x))$. Conversely, suppose this holds in every stalk $R_x$ for a fixed $a \in R$. Then in $R_x$, either $\bar{a}_x = \bar{v}_x$ ($\bar{v}_x \bar{w}_x = \bar{1}_x$) or $\bar{a}_x = \bar{u}_x + \bar{v}_x$ ($\bar{u}_x \bar{s}_x = \bar{1}_x$, $\bar{v}_x \bar{t}_x = \bar{1}_x$). Lifting the elements involved to $R$, the corresponding relations hold modulo a finite sum $\sum_{j=1}^m b_j R$ with $b_j \in \mathfrak{m}_x$. Because $\mathfrak{m}_x$ is a prime ideal of $B(R)$, the idempotent $e_x := \prod_{j=1}^m (1 - b_j)$ belongs to $B(R) \setminus \mathfrak{m}_x$ and annihilates all $b_j$ ($e_x b_j = 0$); hence on the clopen neighborhood $N(e_x) = \{y \in X \mid e_x \notin \mathfrak{m}_y\}$, either $a e_x \in U(e_x R)$ or $a e_x \in U(e_x R) + U(e_x R)$. By compactness of $X$, finitely many neighborhoods $N(e_{x_1}), \dots, N(e_{x_k})$ cover $X$. Setting $f_i := e_{x_i} \prod_{j < i}(1 - e_{x_j}) \in B(R)$ produces pairwise orthogonal idempotents such that $\sum_{i=1}^k f_i = 1 - \prod_{i=1}^k (1 - e_{x_i}) = 1$ (since $\prod_{i=1}^k (1 - e_{x_i})$ lies in every $\mathfrak{m}_y$, $y \in X$, and $B(R)$ is semiprimitive). As $f_i e_{x_i} = f_i$, each $a f_i$ lies in $U(f_i R)$ or in $U(f_i R) + U(f_i R)$. Letting $e$ be the sum of those $f_i$ on which $a f_i \in U(f_i R) + U(f_i R)$ yields a global idempotent $e \in E(R)$ with the desired decomposition.
\end{proof}

\begin{corollary}\label{cor:semilocal-comm}
{\sl A commutative connected semilocal ring $R$ \textup{(}$E(R) = \{0,1\}$\textup{)} is strongly clear if and only if $R$ is local or no residue field of $R$ is isomorphic to $\mathbb{F}_2$. More generally, any commutative semilocal ring $R \cong \prod_{j=1}^r R_j$ \textup{(}$E(R_j) = \{0, 1\}$\textup{)} is strongly clear if and only if each direct factor $R_j$ is either local or has no residue field isomorphic to $\mathbb{F}_2$.}
\end{corollary}

\begin{proof}[Proof]
In the connected case, write $R/J(R) \cong \prod_{i=1}^m F_i$. If $m = 1$, then $R$ is local and hence clean (in particular, strongly clear). If $m \ge 2$ and $|F_i| \ge 3$ for all $i$, then $R/J(R)$ is $2$-good, and since units lift modulo $J(R)$, $R$ itself is $2$-good (hence strongly clear). If $m \ge 2$ and $F_1 \cong \mathbb{F}_2$, let $a \in R$ be a lift of $(1, 0, \dots, 0) \in \prod_{i=1}^m F_i$; then $a \notin U(R)$ (since it vanishes in $F_2$) and $a \notin U(R) + U(R)$ (since every sum of two units in $F_1 \cong \mathbb{F}_2$ equals $1 + 1 = 0 \neq 1$), so $a \notin \mathrm{SClear}(R)$ by Theorem~\ref{thm:pierce}. For a general commutative semilocal ring $R$, the reduction map $E(R) \to E(R/J(R))$ is injective (as $e - f \in J(R)$ and $(e - f)^3 = e - f$ imply $e = f$), so $E(R)$ is finite and $R$ decomposes into finitely many connected semilocal factors $R_j$.
\end{proof}

For instance, the connected semilocal domain $\mathbb{Z}_{(3)} \cap \mathbb{Z}_{(5)}$ is $2$-good (strongly clear) without being clean, whereas in $\mathbb{Z}_{(2)} \cap \mathbb{Z}_{(3)}$ the element $3$ is not clear.

\begin{proposition}\label{prop:hereditary}
{\sl\begin{itemize}
    \item[1)] If $R$ is an abelian ring \textup{(}$E(R) \subseteq Z(R)$\textup{)}, then $\mathrm{U}_{\mathrm{reg}}(R) = \mathrm{S}_{\mathrm{reg}}(R)$, and hence $\mathrm{SClear}_{\mathrm{ur}}(R) = \mathrm{SClear}_{\mathrm{sr}}(R)$.
    \item[2)] The classes $\mathrm{SClear}_{\mathrm{ur}}$ and $\mathrm{SClear}_{\mathrm{sr}}$ are closed under arbitrary direct products and unital homomorphic images.
    \item[3)] The center of a strongly clear ring need not be clear \textup{(}$M_2(\mathbb{Z})$ is $2$-good, whereas $Z(M_2(\mathbb{Z})) \cong \mathbb{Z}$ is not clear\textup{)}, being strongly clear is not a Morita invariant \textup{(}$\mathbb{Z}_{(2)}$ is strongly clear, whereas $M_n(\mathbb{Z}_{(2)})$ is not strongly clear for any $n \ge 2$ by Proposition~\ref{prop:Z2-non-sclear}\textup{)}, and the $2$-good and clear properties do not pass to corners $eRe$ \textup{(}$M_2(\mathbb{Z}) \supset E_{11} M_2(\mathbb{Z}) E_{11} \cong \mathbb{Z}$\textup{)}.
\end{itemize}}
\end{proposition}

\begin{proof}[Proof]
In $1)$, $eu = ue$ for all $e \in E(R)$ and $u \in U(R)$, so $\mathrm{U}_{\mathrm{reg}}(R) = \mathrm{S}_{\mathrm{reg}}(R)$ by Theorem~\ref{thm:sclear-equiv}. In $2)$, addition, multiplication, and commutativity are preserved componentwise and under unital ring homomorphisms. In $3)$, $M_2(\mathbb{Z})$ is $2$-good by Henriksen's theorem~\cite{Hen74}, whereas $\mathbb{Z}$ is not clear (for example, $3 \notin \{-2, -1, 0, 1, 2\} = \mathrm{Clear}(\mathbb{Z})$~\cite{ZDR21}).
\end{proof}

Whether every strongly clear ring is directly finite ($xy = 1 \Rightarrow yx = 1$) naturally extends Nicholson's well-known question for strongly clean rings~\cite{Nic99}; direct finiteness holds automatically for all abelian, local, and strongly $\pi$-regular strongly clear rings.

\section{Strongly clear matrices over local and semilocal rings}

Over a commutative local ring $R$, the theory of strongly clean matrices developed by Borooah, Diesl, and Dorsey~\cite{BDD07, BDD08} and Fan and Yang~\cite{FY08} requires $R$ to satisfy the $n$-SRC condition (such as Henselianity) for $M_n(R)$ to be strongly clean. For strong clearness, the landscape is much broader and is governed by a sharp residue-field dichotomy.

\begin{theorem}\label{thm:local-dichotomy}
{\sl\begin{itemize}
    \item[1)] Let $R$ be a commutative semilocal ring \textup{(}in particular, a commutative local ring\textup{)} no residue field of which is isomorphic to $\mathbb{F}_2$ \textup{(}i.e., $|R/\mathfrak{m}| \ge 3$ for all $\mathfrak{m} \in \mathrm{Max}(R)$\textup{)}. Then for every $n \ge 1$, both $M_n(R)$ and $T_n(R)$ are {\it strongly $2$-good}: every matrix $A$ decomposes as $A = U_1 + U_2$ with $U_1, U_2 \in R[A] \cap \mathrm{GL}_n(R)$ \textup{(}or $R[A] \cap U(T_n(R))$ when $A \in T_n(R)$\textup{)}. In particular, $M_n(R)$ and $T_n(R)$ belong to $\mathrm{SClear}_{\mathrm{sr}}$.
    \item[2)] Let $R$ be a commutative local ring with residue field $R/J(R) \cong \mathbb{F}_2$. For any matrix $A \in M_2(R)$, the following conditions are equivalent:
    \[
    A \in \mathrm{SClear}_{\mathrm{ur}}(M_2(R)) \iff A \in \mathrm{SClear}_{\mathrm{sr}}(M_2(R)) \iff A \text{ is strongly clean in } M_2(R).
    \]
    Consequently, $M_2(R)$ is strongly clear if and only if $M_2(R)$ is strongly clean \textup{(}that is, $R$ is a $2$-SRC ring~\cite{BDD08}\textup{)}.
\end{itemize}}
\end{theorem}
\begin{proof}[Proof]
$1)$ Let $\mathfrak{m}_1, \dots, \mathfrak{m}_s$ be the distinct maximal ideals of $R$, and set $F_i := R/\mathfrak{m}_i$ ($|F_i| \ge 3$). Fix $A \in M_n(R)$ and let $\bar{A}_i \in M_n(F_i)$ denote its reduction modulo $\mathfrak{m}_i$. The finite-dimensional commutative $F_i$-algebra $B_i := F_i[\bar{A}_i]$ has finitely many maximal ideals, and its residue fields $K_{ij}$ are extensions of $F_i$, so $|K_{ij}^*| \ge |F_i| - 1 \ge 2$. In each field $K_{ij}$, every element $c$ is a sum of two nonzero elements (write $0 = 1 + (-1)$, and for $c \neq 0$ pick $u \in K_{ij}^* \setminus \{c\}$ and $v = c - u \in K_{ij}^*$). By the Chinese Remainder Theorem on $B_i/J(B_i)$ and unit lifting modulo the nilpotent ideal $J(B_i)$, there exists a polynomial $\bar{p}_i(t) \in F_i[t]$ of degree strictly less than $n$ such that $\bar{p}_i(\bar{A}_i)$ and $\bar{A}_i - \bar{p}_i(\bar{A}_i)$ are units in $B_i$ (hence in $M_n(F_i)$). Applying the Chinese Remainder Theorem coefficientwise to $\bar{p}_1(t), \dots, \bar{p}_s(t)$, we find $p_1(t) \in R[t]$ such that $p_1(t) \equiv \bar{p}_i(t) \pmod{\mathfrak{m}_i R[t]}$ for all $i = 1, \dots, s$. Put $U_1 := p_1(A)$ and $U_2 := A - p_1(A)$. Then $U_1 + U_2 = A$ with $U_1, U_2 \in R[A] \subseteq \mathrm{comm}^2(A)$, and reduction modulo each $\mathfrak{m}_i$ shows $\det(U_1), \det(U_2) \notin \mathfrak{m}_i$ for all $i$; hence $\det(U_1), \det(U_2) \in U(R)$ and $U_1, U_2 \in \mathrm{GL}_n(R)$. If $A \in T_n(R)$, then $U_1, U_2 \in T_n(R) \cap \mathrm{GL}_n(R) = U(T_n(R))$, because over a commutative ring the inverse of an upper triangular matrix with unit diagonal entries is again upper triangular. (This extends the field-level theorem of Tang and Zhou~\cite{TZ13} for $|F| \ge 3$ simultaneously to any commutative semilocal ring.)

$2)$ Set $\mathfrak{m} := J(R)$, so $R/\mathfrak{m} \cong \mathbb{F}_2$, and suppose $A = R_0 + U \in \mathrm{SClear}_{\mathrm{ur}}(M_2(R))$, where $R_0 = EW \in \mathrm{U}_{\mathrm{reg}}(M_2(R))$ ($E \in E(M_2(R))$, $W \in \mathrm{GL}_2(R)$), $U \in \mathrm{GL}_2(R)$, and $R_0 U = U R_0$. Writing $\bar{X} \in M_2(\mathbb{F}_2)$ for the reduction of $X$ modulo $\mathfrak{m}$, we analyze $\mathrm{rank}(\bar{R}_0)$:
\begin{itemize}
    \item $\mathrm{rank}(\bar{R}_0) = 0$: then $R_0 \in M_2(\mathfrak{m}) = J(M_2(R))$, so $A = U + R_0 \in \mathrm{GL}_2(R)$ is strongly clean.
    \item $\mathrm{rank}(\bar{R}_0) = 1$: then $E \in E(M_2(R))$ is non-trivial and hence conjugate over the local ring $R$ to $\mathrm{diag}(1, 0)$ (as finitely generated projective $R$-modules are free). In a conjugate basis, $R_0 = \left(\begin{smallmatrix} w_{11} & w_{12} \\ 0 & 0 \end{smallmatrix}\right)$ with $w_{11} = \mathrm{tr}(R_0)$. If $w_{11} \in \mathfrak{m}$, then $\bar{R}_0^2 = 0$, and since $\bar{U}^{-1}\bar{R}_0$ commutes with $\bar{U}$ in $M_2(\mathbb{F}_2)$, we have $(\bar{U}^{-1}\bar{R}_0)^2 = \bar{U}^{-2}\bar{R}_0^2 = 0$; hence $\bar{A} = \bar{U}(I_2 + \bar{U}^{-1}\bar{R}_0) \in \mathrm{GL}_2(\mathbb{F}_2)$ and $A \in \mathrm{GL}_2(R)$ (strongly clean). If $w_{11} \in U(R)$, further conjugation $P R_0 P^{-1}$ by $P = \left(\begin{smallmatrix} 1 & w_{11}^{-1} w_{12} \\ 0 & 1 \end{smallmatrix}\right) \in \mathrm{GL}_2(R)$ reduces $R_0$ to $\mathrm{diag}(w_{11}, 0) \in \mathrm{S}_{\mathrm{reg}}(M_2(R))$; then $R_0 U = U R_0$ forces $U$ to be diagonal $\mathrm{diag}(u_1, u_2)$, so $A$ is conjugate to $\mathrm{diag}(w_{11} + u_1, u_2)$, which is automatically strongly clean over the local ring $R$.
\item $\mathrm{rank}(\bar{R}_0) = 2$: then $R_0 \in \mathrm{GL}_2(R)$, so $A$ is strongly $2$-good. Over $\mathbb{F}_4$, the commuting matrices $\bar{R}_0, \bar{U} \in \mathrm{GL}_2(\mathbb{F}_2)$ are simultaneously upper-triangularizable. Every matrix in $\mathrm{GL}_2(\mathbb{F}_2)$ has characteristic polynomial $(t + 1)^2$ or $t^2 + t + 1$, so its eigenvalues over $\mathbb{F}_4$ are $\{1, 1\}$ or $\{\zeta_3, \zeta_3^2\}$ ($\zeta_3 \in \mathbb{F}_4 \setminus \mathbb{F}_2$). Checking all sums of eigenvalues ($\{1,1\} + \{1,1\} \to \{0,0\}$; $\{1,1\} + \{\zeta_3,\zeta_3^2\} \to \{\zeta_3^2,\zeta_3\}$; $\{\zeta_3,\zeta_3^2\} + \{\zeta_3,\zeta_3^2\} \to \{0,0\}$ or $\{1,1\}$) shows that the eigenvalue pair of $\bar{A}$ is never $\{0, 1\}$. Therefore either $\bar{A} \in \mathrm{GL}_2(\mathbb{F}_2)$ ($A \in \mathrm{GL}_2(R)$) or $I_2 - \bar{A} \in \mathrm{GL}_2(\mathbb{F}_2)$ ($I_2 - A \in \mathrm{GL}_2(R)$), so $A$ is strongly clean.
\end{itemize}
The reverse implications are immediate.
\end{proof}

When $n \ge 3$ and $R/J(R) \cong \mathbb{F}_2$, the equivalence with strong cleanness breaks down at the level of individual matrices, yet $M_n(\mathbb{Z}_{(2)})$ still fails to be strongly clear for every $n \ge 2$.

\begin{proposition}\label{prop:Z2-non-sclear}
{\sl
\begin{itemize}
    \item[1)] For every odd prime $p$ and every $n \ge 1$, the matrix rings $M_n(\mathbb{Z}_{(p)})$ and $T_n(\mathbb{Z}_{(p)})$ are strongly $2$-good \textup{(}hence $\mathrm{SClear}_{\mathrm{sr}}$\textup{)}, whereas for $n \ge 2$, $M_n(\mathbb{Z}_{(p)})$ is not strongly clean \textup{(}for instance, $A_p^{(2)} = \left(\begin{smallmatrix} 0 & -p \\ 1 & 1 \end{smallmatrix}\right) \in M_2(\mathbb{Z}_{(p)})$ is strongly $2$-good but not strongly clean\textup{)}.
    \item[2)] For every $n \ge 2$, $M_n(\mathbb{Z}_{(2)})$ is not strongly clear even in the sense of $\mathrm{SClear}_{\mathrm{ur}}$ \textup{(}in contrast to the Henselian $2$-adic integers $\mathbb{Z}_2$, where $M_n(\mathbb{Z}_2)$ is strongly clean and strongly clear~\cite{BDD08, CYZ06}\textup{)}.
    \item[3)] For $n = 3$ over $\mathbb{Z}_{(2)}$, the inclusion $\mathrm{SClean}(M_3(\mathbb{Z}_{(2)})) \subsetneq \mathrm{SClear}_{\mathrm{sr}}(M_3(\mathbb{Z}_{(2)}))$ is strict: the matrix $A_3 = \left(\begin{smallmatrix} 0 & 1 & 1 \\ 1 & -2 & -1 \\ 1 & 1 & -2 \end{smallmatrix}\right)$ is strongly $2$-good but not strongly clean.
\end{itemize}}
\end{proposition}

\begin{proof}[Proof]
$1)$ Strong $2$-goodness of $M_n(\mathbb{Z}_{(p)})$ and $T_n(\mathbb{Z}_{(p)})$ follows from Theorem~\ref{thm:local-dichotomy}$1)$. For $A_p^{(2)}$, we have $A_p^{(2)} = -I_2 + (A_p^{(2)} + I_2)$ with $\det(A_p^{(2)} + I_2) = p + 2 \in U(\mathbb{Z}_{(p)})$, yet $\det(A_p^{(2)}) = p \notin U(\mathbb{Z}_{(p)})$, $\det(I_2 - A_p^{(2)}) = p \notin U(\mathbb{Z}_{(p)})$, and $t^2 - t + p$ has discriminant $1 - 4p < 0$ and is irreducible over $\mathbb{Q}$; hence $A_p^{(2)}$ is not strongly clean.

$2)$ Let $A \in M_n(\mathbb{Z}_{(2)})$ be the companion matrix of $f(t) = t^n - 3t^{n-1} + 6$ (with columns $e_2, e_3, \dots, e_n, (-6, 0, \dots, 0, 3)^T$), which is irreducible over $\mathbb{Q}$ by Eisenstein's criterion at $p = 3$. Since the first column of $\sum_{k=0}^{n-1} c_k A^k$ is $(c_0, c_1, \dots, c_{n-1})^T$, we have $\mathrm{comm}_{M_n(\mathbb{Z}_{(2)})}(A) = M_n(\mathbb{Z}_{(2)}) \cap \mathbb{Q}[A] = \mathbb{Z}_{(2)}[A]$, a subring of the field $\mathbb{Q}[A]$. If $A = R_0 + U$ with $R_0 \in \mathrm{U}_{\mathrm{reg}}(M_n(\mathbb{Z}_{(2)})) \cap \mathbb{Z}_{(2)}[A]$ and $U \in \mathrm{GL}_n(\mathbb{Z}_{(2)}) \cap \mathbb{Z}_{(2)}[A]$, taking determinants in $R_0 W R_0 = R_0$ ($W \in \mathrm{GL}_n(\mathbb{Z}_{(2)})$) yields either $\det(R_0) = 0$ (hence $R_0 = 0$ in the field $\mathbb{Q}[A]$) or $\det(R_0) \in U(\mathbb{Z}_{(2)})$ ($R_0 \in \mathrm{GL}_n(\mathbb{Z}_{(2)})$). Since $\det A = (-1)^n 6 \notin U(\mathbb{Z}_{(2)})$, $R_0 = 0$ is impossible. Thus $A$ is a sum of two units in $\mathbb{Z}_{(2)}[A]$; however, $f(t) \equiv t^{n-1}(t - 1) \pmod{2}$ induces a surjective homomorphism $\varphi : \mathbb{Z}_{(2)}[A] \to \mathbb{F}_2$ ($A \mapsto 1$), which maps any sum of two units to $1 + 1 = 0 \neq 1$, a contradiction.

$3)$ Let $U_1 := \left(\begin{smallmatrix} 0 & 0 & 1 \\ 1 & 0 & -2 \\ 0 & 1 & 0 \end{smallmatrix}\right) \in \mathrm{GL}_3(\mathbb{Z})$ (the companion matrix of $t^3 + 2t - 1$). Direct computation gives $A_3 = U_1 + U_1^2$ (strongly $2$-good in $M_3(\mathbb{Z}) \subseteq M_3(\mathbb{Z}_{(2)})$) and characteristic polynomial $h(t) = \det(tI_3 - A_3) = t^3 + 4t^2 + 3t - 4$. Checking the rational root candidates $\pm 1, \pm 2, \pm 4$ shows $h(t)$ has no rational roots and is therefore irreducible over $\mathbb{Q}$. Hence $\mathrm{comm}_{M_3(\mathbb{Z}_{(2)})}(A_3)$ has no non-trivial idempotents, while $\det(A_3) = 4 \notin U(\mathbb{Z}_{(2)})$ and $\det(I_3 - A_3) = h(1) = 4 \notin U(\mathbb{Z}_{(2)})$, so $A_3$ is not strongly clean.
\end{proof}

The polynomial/eigenvalue method of Theorem~\ref{thm:local-dichotomy}$1)$ extends to arbitrary {\it noncommutative local rings} whenever the center provides sufficiently many distinct residue units.

\begin{proposition}\label{prop:noncomm-local-central}
{\sl Let $R$ be an arbitrary \textup{(}possibly noncommutative\textup{)} local ring and let $n \ge 2$. If the center $Z(R)$ contains $n$ units $c_1, \dots, c_n$ that are pairwise incongruent modulo $J(R)$, then both $M_n(R)$ and $T_n(R)$ are strongly $2$-good \textup{(}in particular, $\mathrm{SClear}_{\mathrm{sr}}$\textup{)}. In particular, if $2 \in U(R)$, then $M_2(R)$ and $T_2(R)$ are strongly $2$-good and $\mathrm{SClear}_{\mathrm{sr}}$, regardless of whether $R$ is bleached.}
\end{proposition}
\begin{proof}[Proof]
Let $D := R/J(R)$ be the residue division ring, $Z(D)$ its center (a field), and $\bar{c}_1, \dots, \bar{c}_n \in Z(D)^*$ the distinct nonzero images of $c_1, \dots, c_n$. For any matrix $\bar{A} \in M_n(D)$, eigenvectors $v_1, \dots, v_m \in D^n$ corresponding to pairwise distinct central eigenvalues $\lambda_1, \dots, \lambda_m \in Z(D)$ ($\bar{A} v_j = v_j \lambda_j = \lambda_j v_j$) are right $D$-linearly independent: if $\sum_{j=1}^k v_j d_j = 0$ were a shortest non-trivial relation ($d_j \in D$), applying $\bar{A}$ and subtracting $\lambda_k \sum_{j=1}^k v_j d_j = 0$ (using centrality $\lambda_j \in Z(D)$) would yield $\sum_{j=1}^{k-1} (\lambda_j - \lambda_k) v_j d_j = 0$, a contradiction. Thus $\bar{A}$ has at most $n$ distinct eigenvalues in $Z(D)$.

Now let $A \in M_n(R)$. If $A \in \mathrm{GL}_n(R)$, then since $n \ge 2$ gives $|Z(D)^*| \ge 2$, we can pick $c \in \{c_1, \dots, c_n\}$ with $\bar{c} \neq 1$; then both $c$ and $1 - c$ lie outside $J(R)$ (and in the local ring $R$ we have $c, 1 - c \in Z(R) \cap U(R)$), so $A = cA + (1 - c)A$ is a sum of two commuting units. If $A \notin \mathrm{GL}_n(R)$, then $\bar{A}$ is singular over $D$, so $0 \in Z(D)$ is already an eigenvalue of $\bar{A}$, leaving at most $n - 1$ nonzero eigenvalues in $Z(D)$. Hence at least one $\bar{c}_j$ ($1 \le j \le n$) is not an eigenvalue of $\bar{A}$, so $\bar{A} - \bar{c}_j I_n \in \mathrm{GL}_n(D)$ and $A - c_j I_n \in \mathrm{GL}_n(R)$; thus $A = c_j I_n + (A - c_j I_n)$ is a sum of two commuting units. If $A \in T_n(R)$, then $c_j I_n, A - c_j I_n \in T_n(R)$, and since $\bar{A} - \bar{c}_j I_n \in T_n(D) \cap \mathrm{GL}_n(D)$ has nonzero diagonal entries, the diagonal entries of $A - c_j I_n$ belong to $U(R)$, giving $A - c_j I_n \in U(T_n(R))$. When $2 \in U(R)$ and $n = 2$, $c_1 = 1$ and $c_2 = -1$ satisfy the hypothesis.
\end{proof}

Table~\ref{tab:small-local} records exact exhaustive counts in $M_2(\mathbb{Z}_m)$ and $T_2(\mathbb{Z}_m)$ ($m = 2, 3, 4, 9$), illustrating Theorem~\ref{thm:local-dichotomy}. Specifically, out of the $256$ matrices in $M_2(\mathbb{Z}_4)$, exactly $100$ are strongly $2$-good: $96$ arise as all $16$ lifts of the $6$ matrices over $\mathbb{F}_2$ whose characteristic polynomial is not $(t+1)^2$ ($0$, three nonzero nilpotent matrices, and two matrices with characteristic polynomial $t^2 + t + 1$), while among the $16$ lifts of $I_2$, exactly $4$ are strongly $2$-good, namely $I_2 + 2M$ with $M \in \mathrm{comm}_{M_2(\mathbb{F}_2)}(\bar{Q}) = \mathbb{F}_2[\bar{Q}]$ ($\bar{Q}^2 + \bar{Q} + I_2 = 0$), i.e., $I_2$, $3I_2$, $\left(\begin{smallmatrix} 1 & 2 \\ 2 & 3 \end{smallmatrix}\right)$, and $\left(\begin{smallmatrix} 3 & 2 \\ 2 & 1 \end{smallmatrix}\right)$.

\begin{table}[ht]
\centering
\caption{Exact counts of matrix classes in $M_2(\mathbb{Z}_m)$ and $T_2(\mathbb{Z}_m)$.}\label{tab:small-local}
\begin{tabular}{@{}lrrrrrrr@{}}
\toprule
Ring & Total & $|U|$ & $|\mathrm{U}_{\mathrm{reg}}|$ & $|\mathrm{S}_{\mathrm{reg}}|$ & $|\mathrm{SClean}|$ & $|\mathrm{SClear}_{\mathrm{sr}}|$ & $|\text{S2-good}|$ \\
\midrule
$M_2(\mathbb{Z}_2)$ & 16 & 6 & 16 & 13 & 16 & 16 & 7 \\
$T_2(\mathbb{Z}_2)$ & 8 & 2 & 7 & 7 & 8 & 8 & 2 \\
$M_2(\mathbb{Z}_3)$ & 81 & 48 & 81 & 73 & 81 & 81 & 81 \\
$T_2(\mathbb{Z}_3)$ & 27 & 12 & 25 & 25 & 27 & 27 & 27 \\
$M_2(\mathbb{Z}_4)$ & 256 & 96 & 169 & 145 & 256 & 256 & 100 \\
$T_2(\mathbb{Z}_4)$ & 64 & 16 & 33 & 33 & 64 & 64 & 16 \\
$M_2(\mathbb{Z}_9)$ & 6\,561 & 3\,888 & 4\,753 & 4\,537 & 6\,561 & 6\,561 & 6\,561 \\
$T_2(\mathbb{Z}_9)$ & 729 & 324 & 433 & 433 & 729 & 729 & 729 \\
\bottomrule
\end{tabular}
\end{table}

\section{Upper triangular matrices $T_2(R)$ and a Sylvester criterion}

We next characterize unit-regular elements and strong clearness in the upper triangular matrix ring $T_2(R)$ over an arbitrary (possibly noncommutative) ring $R$.

\begin{lemma}\label{lem:T2-ureg}
{\sl Let $R$ be an associative ring with identity and let $R_0 = \left(\begin{smallmatrix} r_1 & y \\ 0 & r_2 \end{smallmatrix}\right) \in T_2(R)$. Then $R_0 \in \mathrm{U}_{\mathrm{reg}}(T_2(R))$ if and only if there exist $e_1, e_2 \in E(R)$ and $v_1, v_2 \in U(R)$ such that $r_1 = e_1 v_1$, $r_2 = e_2 v_2$, and $(1 - e_1)y(1 - e_2) = 0$ \textup{(}equivalently, $y \in e_1 R + R e_2$\textup{)}. If $E(R) = \{0, 1\}$, then $\mathrm{U}_{\mathrm{reg}}(T_2(R)) = \mathrm{S}_{\mathrm{reg}}(T_2(R))$ and every nonzero element of $\mathrm{U}_{\mathrm{reg}}(T_2(R))$ has one of the forms $\left(\begin{smallmatrix} v_1 & y \\ 0 & v_2 \end{smallmatrix}\right)$, $\left(\begin{smallmatrix} v_1 & y \\ 0 & 0 \end{smallmatrix}\right)$, or $\left(\begin{smallmatrix} 0 & y \\ 0 & v_2 \end{smallmatrix}\right)$ with $y \in R$ arbitrary.}
\end{lemma}

\begin{proof}[Proof]
A matrix $E = \left(\begin{smallmatrix} e_1 & x \\ 0 & e_2 \end{smallmatrix}\right) \in T_2(R)$ is idempotent if and only if $e_1, e_2 \in E(R)$ and $e_1 x + x e_2 = x$, i.e., $(1 - e_1)x(1 - e_2) = 0$. Writing $x = e_1 x + (1 - e_1)x e_2 \in e_1 R + R e_2$ (and noting $(1 - e_1)(e_1 s_1 + s_2 e_2)(1 - e_2) = 0$) yields $(1 - e_1)x(1 - e_2) = 0 \iff x \in e_1 R + R e_2$.

Since units of $T_2(R)$ have the form $V = \left(\begin{smallmatrix} v_1 & w \\ 0 & v_2 \end{smallmatrix}\right)$ with $v_1, v_2 \in U(R)$ and $w \in R$, the product $EV = \left(\begin{smallmatrix} e_1 v_1 & e_1 w + x v_2 \\ 0 & e_2 v_2 \end{smallmatrix}\right)$ satisfies $r_1 = e_1 v_1$, $r_2 = e_2 v_2$, and $y = e_1 w + x v_2 \in e_1 R + R e_2$. Conversely, given $y = e_1 s_1 + s_2 e_2$, setting $x := (1 - e_1) s_2 e_2 v_2^{-1}$ (so $(1 - e_1)x(1 - e_2) = 0$ and $E \in E(T_2(R))$) and $w := s_1 + e_1 s_2 e_2$ gives $e_1 w + x v_2 = e_1 s_1 + e_1 s_2 e_2 + (1 - e_1) s_2 e_2 = y$, hence $EV = R_0$.

If $E(R) = \{0, 1\}$, then $e_1 = e_2 = 0$ forces $y = 0$ ($R_0 = 0 \in \mathrm{S}_{\mathrm{reg}}(T_2(R))$), while $e_1 = e_2 = 1$ gives $R_0 \in U(T_2(R)) \subseteq \mathrm{S}_{\mathrm{reg}}(T_2(R))$. For $R_0 = \left(\begin{smallmatrix} v_1 & y \\ 0 & 0 \end{smallmatrix}\right)$ ($v_1 \in U(R)$), direct multiplication shows $R_0^{\#} = \left(\begin{smallmatrix} v_1^{-1} & v_1^{-2} y \\ 0 & 0 \end{smallmatrix}\right)$ is a group inverse (as $R_0 R_0^{\#} = R_0^{\#} R_0 = \left(\begin{smallmatrix} 1 & v_1^{-1} y \\ 0 & 0 \end{smallmatrix}\right)$, $R_0^2 R_0^{\#} = R_0$, and $R_0^{\#} R_0 R_0^{\#} = R_0^{\#}$); similarly, for $R_0 = \left(\begin{smallmatrix} 0 & y \\ 0 & v_2 \end{smallmatrix}\right)$, $R_0^{\#} = \left(\begin{smallmatrix} 0 & y v_2^{-2} \\ 0 & v_2^{-1} \end{smallmatrix}\right)$. Thus $\mathrm{U}_{\mathrm{reg}}(T_2(R)) = \mathrm{S}_{\mathrm{reg}}(T_2(R))$.
\end{proof}

\begin{theorem}[Sylvester criterion for $T_2(R)$]\label{thm:T2-sylvester}
{\sl Let $R$ be an associative ring with identity and let $A = \left(\begin{smallmatrix} a & b \\ 0 & d \end{smallmatrix}\right) \in T_2(R)$. Then $A \in \mathrm{SClear}_{\mathrm{ur}}(T_2(R))$ if and only if there exist commuting clear decompositions $a = r_1 + u_1$ and $d = r_2 + u_2$ \textup{(}$r_i = e_i v_i$, $e_i \in E(R)$, $v_i, u_i \in U(R)$, $r_i u_i = u_i r_i$\textup{)} and an element $y \in R$ such that $(1 - e_1)y(1 - e_2) = 0$ and the operator Sylvester equation holds:
\begin{equation}\label{eq:sylvester}
ay - yd = r_1 b - b r_2.
\end{equation}}
\end{theorem}

\begin{proof}[Proof]
Suppose $A = R_0 + U$ with $R_0 = \left(\begin{smallmatrix} r_1 & y \\ 0 & r_2 \end{smallmatrix}\right) \in \mathrm{U}_{\mathrm{reg}}(T_2(R))$, $U = \left(\begin{smallmatrix} u_1 & z \\ 0 & u_2 \end{smallmatrix}\right) \in U(T_2(R))$, and $R_0 U = U R_0$. Additivity yields $a = r_1 + u_1$, $d = r_2 + u_2$, and $z = b - y$; Lemma~\ref{lem:T2-ureg} characterizes $R_0 \in \mathrm{U}_{\mathrm{reg}}(T_2(R))$ by $(1 - e_1)y(1 - e_2) = 0$; and $R_0 U = U R_0$ on the diagonal means $r_i u_i = u_i r_i$ ($i = 1, 2$), while on the $(1, 2)$-entry it reads
\[
r_1(b - y) + y u_2 = u_1 y + (b - y) r_2.\]
Rearranging terms in $y$ gives $y(r_2 + u_2) - (r_1 + u_1)y = b r_2 - r_1 b$, i.e., $yd - ay = br_2 - r_1 b$, which is equivalent to $ay - yd = r_1 b - b r_2$. Conversely, given such $r_1, u_1, r_2, u_2$, and $y$, the matrices $R_0 := \left(\begin{smallmatrix} r_1 & y \\ 0 & r_2 \end{smallmatrix}\right) \in \mathrm{U}_{\mathrm{reg}}(T_2(R))$ and $U := \left(\begin{smallmatrix} u_1 & b - y \\ 0 & u_2 \end{smallmatrix}\right) \in U(T_2(R))$ commute and sum to $A$.
\end{proof}

\begin{corollary}\label{cor:T2-examples}
{\sl
\begin{itemize}
    \item[1)] Over a connected commutative ring $R$ \textup{(}$E(R) = \{0, 1\}$\textup{)}, a matrix $A = \left(\begin{smallmatrix} a & b \\ 0 & d \end{smallmatrix}\right) \in T_2(R)$ belongs to $\mathrm{SClear}_{\mathrm{ur}}(T_2(R))$ \textup{(}equivalently, $\mathrm{SClear}_{\mathrm{sr}}(T_2(R))$\textup{)} if and only if there exist $r_1, r_2 \in \{0\} \cup U(R)$ such that $a - r_1, d - r_2 \in U(R)$, the equation $(a - d)y = (r_1 - r_2)b$ is solvable in $R$, and when $r_1 = r_2 = 0$ one may additionally take $y = 0$ \textup{(}i.e., $A \in U(T_2(R))$\textup{)}.
\item[2)] In $T_2(\mathbb{Z})$, the matrix $\left(\begin{smallmatrix} 1 & b \\ 0 & -2 \end{smallmatrix}\right)$ is strongly clear if and only if $3 \mid b$. In particular, $A_6 = \left(\begin{smallmatrix} 1 & 1 \\ 0 & -2 \end{smallmatrix}\right)$ is clear in $T_2(\mathbb{Z})$ but not strongly clear in $T_2(\mathbb{Z})$, whereas $A_5 = \left(\begin{smallmatrix} 1 & 3 \\ 0 & -2 \end{smallmatrix}\right) \in \mathrm{SClear}_{\mathrm{sr}}(T_2(\mathbb{Z}))$ is neither clean nor $2$-good.
\item[3)] Over a local ring $R$ with $R/J(R) \cong \mathbb{F}_2$ and $a \in 1 + J(R)$, $d \in J(R)$, the condition $A \in \mathrm{SClear}_{\mathrm{ur}}(T_2(R))$ reduces to the existence of $r_2 \in -1 + J(R)$ such that $-b r_2 \in \mathrm{im}(l_a - r_d)$ \textup{(}whereas strong cleanness of all such matrices is equivalent to $b \in \mathrm{im}(l_a - r_d)$, i.e., the bleached condition~\cite{BDD07}\textup{)}.
\end{itemize}}
\end{corollary}

\begin{proof}[Proof]
$1)$ Since $E(R) = \{0, 1\}$, we have $\mathrm{U}_{\mathrm{reg}}(T_2(R)) = \mathrm{S}_{\mathrm{reg}}(T_2(R))$ by Lemma~\ref{lem:T2-ureg}, and $(1 - e_1)y(1 - e_2) = 0$ forces $y = 0$ precisely when $e_1 = e_2 = 0$ ($r_1 = r_2 = 0$).

$2)$ For $a = 1$ and $d = -2$ in $\mathbb{Z}$, the only representations $1 = r_1 + u_1$ and $-2 = r_2 + u_2$ with $r_i \in \{-1, 0, 1\}$ and $u_i \in \{-1, 1\}$ are $r_1 = 0, u_1 = 1$ and $r_2 = -1, u_2 = -1$. Equation~\eqref{eq:sylvester} then becomes $3y = b$, i.e., $3 \mid b$. When $b = 1$, $A_6 = \left(\begin{smallmatrix} 0 & 0 \\ 0 & -1 \end{smallmatrix}\right) + \left(\begin{smallmatrix} 1 & 1 \\ 0 & -1 \end{smallmatrix}\right)$ is clear, but $3 \nmid 1$; when $b = 3$, $A_5 = \left(\begin{smallmatrix} 0 & 1 \\ 0 & -1 \end{smallmatrix}\right) + \left(\begin{smallmatrix} 1 & 2 \\ 0 & -1 \end{smallmatrix}\right) \in \mathrm{SClear}_{\mathrm{sr}}(T_2(\mathbb{Z}))$, while $-2 \notin \{-1, 0, 1, 2\}$ rules out clean and $2$-good decompositions in $T_2(\mathbb{Z})$.

$3)$ Modulo $J(R)$, $a \equiv 1$ allows only $r_1 = 0$ ($u_1 \in 1 + J(R)$), and $d \equiv 0$ allows only $r_2 \in -1 + J(R) \subseteq U(R)$ ($u_2 = d - r_2 \in 1 + J(R)$), giving $r_1 b - b r_2 = -b r_2$. By contrast, a strongly clean decomposition $A = E + U$ ($E \in E(T_2(R))$, $U \in U(T_2(R))$) forces $E = \left(\begin{smallmatrix} 0 & x \\ 0 & 1 \end{smallmatrix}\right)$, and $AE = EA \iff ax - xd = b$.
\end{proof}

\section{Strongly clear matrices over PIDs, B\'ezout domains, and EDRs}

Over any elementary divisor ring (EDR) $R$, the full matrix ring $M_n(R)$ ($n \ge 2$) is $2$-good (and hence clear) by Henriksen's theorem~\cite{Hen74}. However, strong clearness is invariant only under similarity $PAP^{-1}$, rather than matrix equivalence $PAQ$, and thus can fail over $\mathbb{Z}$ or $k[x]$.

\begin{theorem}\label{thm:domain-criteria}
{\sl Let $R$ be a commutative integral domain, $K := \mathrm{Frac}(R)$, and $A \in M_n(R)$ \textup{(}$n \ge 2$\textup{)}.
\begin{itemize}
    \item[1)] \textup{(Irreducible characteristic polynomial.)} If $f_A(t) := \det(tI_n - A)$ is irreducible over $K$, then $E(M_n(R)) \cap \mathrm{comm}(A) = \{0, I_n\}$ and $\mathrm{U}_{\mathrm{reg}}(M_n(R)) \cap \mathrm{comm}(A) = \{0\} \cup (\mathrm{GL}_n(R) \cap \mathrm{comm}(A))$. Hence $A \in \mathrm{SClear}_{\mathrm{ur}}(M_n(R)) \iff A \in \mathrm{SClear}_{\mathrm{sr}}(M_n(R)) \iff$ either $A \in \mathrm{GL}_n(R)$ or $A$ is strongly $2$-good in $M_n(R)$.
\item[2)] \textup{(Scalar matrices.)} Every scalar matrix $cI_n$ \textup{(}$c \in R$, $n \ge 2$\textup{)} is strongly $2$-good and belongs to $\mathrm{SClear}_{\mathrm{sr}}(M_n(R))$.
\item[3)] \textup{(Diagonal matrices with distinct entries.)} If $A$ is similar over $R$ to $\mathrm{diag}(d_1, \dots, d_n)$ with $d_i \neq d_j$ for $i \neq j$, then $A \in \mathrm{SClear}_{\mathrm{ur}}(M_n(R)) \iff A \in \mathrm{SClear}_{\mathrm{sr}}(M_n(R)) \iff d_i \in U(R) \cup (U(R) + U(R))$ for all $i = 1, \dots, n$.
\end{itemize}}
\end{theorem}

\begin{proof}[Proof]
$1)$ Since $f_A(t)$ is irreducible over $K$, $A$ is cyclic over $K$, so $\mathrm{comm}_{M_n(K)}(A) = K[A]$ is a field. If $R_0 \in \mathrm{U}_{\mathrm{reg}}(M_n(R)) \cap \mathrm{comm}(A)$ satisfies $R_0 W R_0 = R_0$ ($W \in \mathrm{GL}_n(R)$), taking determinants gives $\det(R_0)^2 \det(W) = \det(R_0)$ in the domain $R$, so either $\det(R_0) = 0$ (which means $R_0 = 0$ in the field $K[A]$) or $\det(R_0) \in U(R)$ ($R_0 \in \mathrm{GL}_n(R)$). If $R_0 = 0$, then $A = U \in \mathrm{GL}_n(R)$; if $R_0 \in \mathrm{GL}_n(R)$, then $A$ is strongly $2$-good.

$2)$ Write $n$ as a sum of blocks of sizes $2$ and $3$ ($n = 2k$ or $n = 2k + 3$ with $k \ge 0$). On each block, apply the explicit commuting decompositions
\[c I_2 = \begin{pmatrix} c & 1 \\ -1 & 0 \end{pmatrix} + \begin{pmatrix} 0 & -1 \\ 1 & c \end{pmatrix}, \qquad c I_3 = \begin{pmatrix} c & 1 & 0 \\ 0 & c & 1 \\ -1 & 0 & 0 \end{pmatrix} + \begin{pmatrix} 0 & -1 & 0 \\ 0 & 0 & -1 \\ 1 & 0 & c \end{pmatrix}.
\]
In the $2 \times 2$ block, the two summands are mutually inverse in $\mathrm{GL}_2(R)$; in the $3 \times 3$ block, the first summand $U_1$ has determinant $-1$ and inverse $\left(\begin{smallmatrix} 0 & 0 & -1 \\ 1 & 0 & c \\ -c & 1 & 0 \end{smallmatrix}\right)$, while $U_2$ has determinant $+1$ and inverse $\left(\begin{smallmatrix} 0 & -c & 1 \\ -1 & 0 & 0 \\ 0 & -1 & 0 \end{smallmatrix}\right)$, and $U_2 = cI_3 - U_1$ commutes with $U_1$.

$3)$ Let $D = \mathrm{diag}(d_1, \dots, d_n)$ with $d_i \neq d_j$ ($i \neq j$). If $BD = DB$ for $B = (b_{ij}) \in M_n(R)$, then $(d_i - d_j) b_{ij} = 0$, so $b_{ij} = 0$ for all $i \neq j$. Thus in any commuting decomposition $D = R_0 + U$, both $R_0 = \mathrm{diag}(r_1, \dots, r_n)$ and $U = \mathrm{diag}(u_1, \dots, u_n)$ are diagonal with $u_i \in U(R)$. From the $(i, i)$-entry of $R_0 W R_0 = R_0$ ($W = (w_{ij}) \in \mathrm{GL}_n(R)$), we get $r_i^2 w_{ii} = r_i$, so in the domain $R$ either $r_i = 0$ or $r_i w_{ii} = 1$, i.e., $r_i \in \{0\} \cup U(R)$. Hence $d_i = r_i + u_i \in U(R) \cup (U(R) + U(R))$ for all $i$. Conversely, if each $d_i = r_i + u_i$ with $r_i \in \{0\} \cup U(R)$ and $u_i \in U(R)$, then $R_0 = \mathrm{diag}(r_1, \dots, r_n) \in \mathrm{S}_{\mathrm{reg}}(M_n(R))$ (with group inverse $\mathrm{diag}(r_1^{\#}, \dots, r_n^{\#})$, where $0^{\#} = 0$ and $r_i^{\#} = r_i^{-1}$ for $r_i \in U(R)$) commutes with $U = \mathrm{diag}(u_1, \dots, u_n) \in \mathrm{GL}_n(R)$.
\end{proof}

In particular, by Theorem~\ref{thm:domain-criteria}$2)$, $3I_2 \in M_2(\mathbb{Z})$ is strongly $2$-good (even though it is not clean in $M_2(\mathbb{Z})$, as any idempotent $E \in E(M_2(\mathbb{Z}))$ is $0$, $I_2$, or conjugate to $\mathrm{diag}(1,0)$, giving $\det(3I_2 - E) \in \{9, 4, 6\}$), and $\mathrm{diag}(1, 3, 3) \in M_3(\mathbb{Z})$ (via $\mathrm{diag}(0,1,1)\mathrm{diag}(1, U_1) + \mathrm{diag}(1, U_2)$ with $U_1 + U_2 = 3I_2$) belongs to $\mathrm{SClear}_{\mathrm{sr}}(M_3(\mathbb{Z}))$ while being neither strongly clean (in $\mathrm{comm}(\mathrm{diag}(1,3,3)) = \mathbb{Z} \times M_2(\mathbb{Z})$, $3I_2$ is not clean) nor strongly $2$-good ($1$ is not $2$-good in $\mathbb{Z}$). Conversely, $\mathrm{diag}(1, 3) \in M_2(\mathbb{Z})$ is not strongly clear (since $3 \notin \mathrm{Clear}(\mathbb{Z})$), and $A_1 = \left(\begin{smallmatrix} 0 & -2 \\ 1 & 1 \end{smallmatrix}\right) \in M_2(\mathbb{Z})$ (with $f_{A_1}(t) = t^2 - t + 2$ irreducible over $\mathbb{Q}$) fails to lie in $\mathrm{SClear}_{\mathrm{ur}}(M_2(\mathbb{Z}))$ by Theorem~\ref{thm:domain-criteria}$1)$ and Proposition~\ref{prop:Z2-non-sclear}$2)$, despite being both clean and $2$-good.

Whereas over the semilocal PID $\mathbb{Z}_{(3)} \cap \mathbb{Z}_{(5)}$ we have $\mathrm{SClear}_{\mathrm{sr}}(M_n(R)) = \mathrm{SClear}_{\mathrm{ur}}(M_n(R)) = M_n(R)$ by Theorem~\ref{thm:local-dichotomy}$1)$, over classical non-local PIDs such as $\mathbb{Z}$ and $k[x]$ (for any field $k$), the two strongly clear classes diverge strictly.

\begin{theorem}[Strict separation $\mathrm{SClear}_{\mathrm{sr}} \subsetneq \mathrm{SClear}_{\mathrm{ur}}$]\label{thm:strict-ur-sr}
{\sl Let $R$ be a commutative integral domain and let $p \in R \setminus (\{0\} \cup U(R))$. The matrix $A_p := \left(\begin{smallmatrix} p + 1 & 1 \\ 0 & 1 \end{smallmatrix}\right)$ always belongs to $\mathrm{SClear}_{\mathrm{ur}}(M_2(R))$. Moreover, $A_p \notin \mathrm{SClear}_{\mathrm{sr}}(M_2(R))$ in each of the following cases:
\begin{itemize}
\item[1)] $1 \notin U(R) + U(R)$ and $p + 1 \notin U(R)$ \textup{(}in particular, $R = \mathbb{Z}$ with $p = 2$, or $R = \mathbb{F}_2[x]$ with $p = x$\textup{)};
    \item[2)] $R = k[x]$ for any field $k$, with $p = x$.
\end{itemize}}
\end{theorem}

\begin{proof}[Proof]
Put $r := \left(\begin{smallmatrix} p & 1 \\ 0 & 0 \end{smallmatrix}\right) = \left(\begin{smallmatrix} 1 & 0 \\ 0 & 0 \end{smallmatrix}\right)\left(\begin{smallmatrix} p & 1 \\ -1 & 0 \end{smallmatrix}\right) \in \mathrm{U}_{\mathrm{reg}}(M_2(R))$ (the second factor has determinant~$1$). Then $A_p = r + I_2 \in \mathrm{SClear}_{\mathrm{ur}}(M_2(R))$. To compute $\mathrm{comm}(A_p) = \mathrm{comm}(r)$, let $B = \left(\begin{smallmatrix} a & b \\ c & d \end{smallmatrix}\right)$; then $Br = \left(\begin{smallmatrix} ap & a \\ cp & c \end{smallmatrix}\right)$ and $rB = \left(\begin{smallmatrix} pa + c & pb + d \\ 0 & 0 \end{smallmatrix}\right)$. Since $p \neq 0$ in the domain $R$, $cp = 0$ gives $c = 0$, and $a = pb + d$ gives $B = dI_2 + br$, so $\mathrm{comm}(A_p) = R I_2 + R r$.

Suppose for contradiction that $A_p = r' + u'$ with $r' = x_0 I_2 + y r \in \mathrm{S}_{\mathrm{reg}}(M_2(R))$ and $u' = (1 - x_0)I_2 + (1 - y)r \in \mathrm{GL}_2(R)$ ($x_0, y \in R$). From $u' = \left(\begin{smallmatrix} (1 - x_0) + (1 - y)p & 1 - y \\ 0 & 1 - x_0 \end{smallmatrix}\right) \in \mathrm{GL}_2(R)$, we obtain $1 - x_0 \in U(R)$ and $(1 - x_0) + (1 - y)p \in U(R)$. On the other hand, $r' = \left(\begin{smallmatrix} x_0 + yp & y \\ 0 & x_0 \end{smallmatrix}\right) \in r'^2 M_2(R)$. Consider the four cases for $(x_0, x_0 + yp)$:
\begin{itemize}
    \item If $x_0 \neq 0$ and $x_0 + yp \neq 0$, then $\det(r') \neq 0$, so $r' \in r'^2 M_2(R)$ (passing to $M_2(K)$, $K = \mathrm{Frac}(R)$) forces $r' \in \mathrm{GL}_2(R)$, giving $x_0 \in U(R)$ and $x_0 + yp \in U(R)$.
\item If $x_0 = 0$ and $x_0 + yp = 0$, then $y = 0$, $r' = 0$, and $u' = A_p$, so $p + 1 = \det(A_p) \in U(R)$.
\item If $x_0 = 0$ and $yp \neq 0$, then $r'^2 = (yp)r'$, so the $(1,2)$-entry of $r'$ (namely $y$) is divisible by $yp$ in $R$; cancelling $y \neq 0$ yields $p \in U(R)$, a contradiction.
    \item If $x_0 + yp = 0$ and $x_0 \neq 0$, then $r' = \left(\begin{smallmatrix} 0 & y \\ 0 & x_0 \end{smallmatrix}\right)$ and $r'^2 = x_0 r'$, so comparing $(1,2)$-entries in $r' \in r'^2 M_2(R)$ yields $y \in x_0 y R$; since $y \neq 0$ (as $x_0 = -yp \neq 0$), this forces $x_0 \in U(R)$.
\end{itemize}

In case~$1)$, $1 \notin U(R) + U(R)$ prevents $x_0 \in U(R)$ and $1 - x_0 \in U(R)$ from holding simultaneously, while $p + 1 \notin U(R)$ rules out $r' = 0$. In case~$2)$, for $R = k[x]$ and $p = x$ we have $U(R) = k^*$, so $1 - x_0 \in k^*$ and $(1 - x_0) + (1 - y)x \in k^*$ force $x_0 \in k \setminus \{1\}$ and $y = 1$; then $x_0 + yp = x_0 + x \neq 0$ and $x_0 + x \notin k^*$, excluding all three cases with $x_0 \neq 0$ or $x_0 + yp = 0$, while $x_0 = 0, yp = x \neq 0$ is impossible since $x \notin k^*$. Thus $A_p \notin \mathrm{SClear}_{\mathrm{sr}}(M_2(R))$.
\end{proof}

Over general {\it commutative B\'ezout domains}, a fundamental divide separates elementary divisor rings from $2$-good (clear) matrix behavior. By the recent negative resolution of Helmer's 1943 problem due to H\"agg and M\"ortberg~\cite{HM26}, there exists a commutative B\'ezout domain $R = \bigcup_n A_n$ over $\mathbb{Q}$ over which the explicit matrix $M = \left(\begin{smallmatrix} 1 + x & y \\ y & 1 - x \end{smallmatrix}\right)$ admits no Smith normal form due to a M\"obius-bundle topological obstruction. Whenever a commutative B\'ezout domain is an elementary divisor ring, every matrix in $M_n(R)$ ($n \ge 2$) is $2$-good and clear~\cite{Hen74}, and every full non-singular $2 \times 2$ matrix is non-trivially clear~\cite{ZDR21}, whereas strong clearness remains governed by the constraints of Theorems~\ref{thm:domain-criteria} and~\ref{thm:strict-ur-sr}.

\section{Some open problems}

We conclude with four open questions arising directly from the results of this paper:

\begin{itemize}
    \item[1.] Does the strongly clear property (in the sense of $\mathrm{SClear}_{\mathrm{ur}}$ or $\mathrm{SClear}_{\mathrm{sr}}$) pass to corners $eRe$ ($e \in E(R)$) of an arbitrary strongly clear ring $R$?
    \item[2.] Is every strongly clear ring $R$ (or at least every $\mathrm{SClear}_{\mathrm{sr}}$ ring) directly finite, that is, does $xy = 1$ imply $yx = 1$?
    \item[3.] Characterize (in analogy with $n$-SRC factorizations~\cite{BDD08, FY08}) strongly clear matrices of order $n \ge 3$ in $M_n(R)$ over commutative local rings with residue field $\mathbb{F}_2$, and determine the exact separation boundaries among $\mathrm{SClean}$, $\mathrm{SClear}_{\mathrm{sr}}$, and $\mathrm{SClear}_{\mathrm{ur}}$ for $n \ge 3$.
    \item[4.] Characterize the commutative principal ideal domains and B\'ezout domains $R$ for which $M_2(R)$ (or $M_n(R)$, $n \ge 2$) is strongly clear in the sense of $\mathrm{SClear}_{\mathrm{sr}}$ or $\mathrm{SClear}_{\mathrm{ur}}$ (in particular, examine B\'ezout domains $R$ for which $R/J(R)$ admits no homomorphic image isomorphic to $\mathbb{F}_2$).
\end{itemize}

\vspace{2ex}
\renewcommand\refname{References}


\begin{thebibliography}{50}

\bibitem{BDD07}
G.~Borooah, A.~J.~Diesl, T.~J.~Dorsey, {\it Strongly clean triangular matrix rings over local rings,} J. Algebra {\bf 312} (2) (2007), 773--797. \doi{10.1016/j.jalgebra.2006.10.029}

\bibitem{BDD08}
G.~Borooah, A.~J.~Diesl, T.~J.~Dorsey, {\it Strongly clean matrix rings over commutative local rings,} J. Pure Appl. Algebra {\bf 212} (1) (2008), 281--296.

\bibitem{BS26}
D.~Bossaler, F.~Siddique, {\it A generalization of exchange rings,} J. Algebra Appl. (2026), Art.~2750206. \doi{10.1142/S0219498827502069}

\bibitem{CKZ21}
M.~\c{C}etin, M.~T.~Ko\c{s}an, J.~\v{Z}emli\v{c}ka, {\it On G-clean rings,} J. Algebra Appl. {\bf 20} (7) (2021), Art.~2150113.

\bibitem{CYZ06}
J.~Chen, X.~Yang, Y.~Zhou, {\it On strongly clean matrix and triangular matrix rings,} Commun. Algebra {\bf 34} (10) (2006), 3659--3674. \doi{10.1080/00927870600860791}

\bibitem{Ehr76}
G.~Ehrlich, {\it Units and one-sided units in regular rings,} Trans. Amer. Math. Soc. {\bf 216} (1976), 81--90.

\bibitem{FY08}
L.~Fan, X.~Yang, {\it Strongly clean matrix rings over commutative rings,} preprint (2008). \url{https://arxiv.org/abs/0803.2176}

\bibitem{HM26}
C.~H\"agg, A.~M\"ortberg, {\it A B\'ezout domain that is not an elementary divisor domain,} preprint (2026). \url{https://arxiv.org/abs/2609.35229}

\bibitem{Hen74}
M.~Henriksen, {\it Two classes of rings obtained from matrix rings,} J. Algebra {\bf 31} (1) (1974), 182--193.

\bibitem{Nic99}
W.~K.~Nicholson, {\it Strongly clean rings and Fitting's lemma,} Commun. Algebra {\bf 27} (8) (1999), 3583--3592.

\bibitem{Sid19}
F.~Siddique, {\it When every endomorphism of a $\Sigma$-injective module is a sum of two commuting automorphisms,} in: Rings, Modules and Codes, Contemp. Math. {\bf 727}, Amer. Math. Soc. (2019), 349--354.

\bibitem{TZ13}
G.~Tang, Y.~Zhou, {\it When is every linear transformation a sum of two commuting invertible ones?,} Linear Algebra Appl. {\bf 439} (11) (2013), 3615--3619. \doi{10.1016/j.laa.2013.09.038}

\bibitem{ZDR21}
B.~V.~Zabavsky, O.~V.~Domsha, O.~M.~Romaniv, {\it Clear rings and clear elements,} Mat. Stud. {\bf 55} (1) (2021), 3--9. \doi{10.30970/ms.55.1.3-9}

\bibitem{ZT05}
H.~Zhang, W.~Tong, {\it Generalized clean rings,} J. Nanjing Univ. Math. Biquarterly {\bf 22} (2) (2005), 183--188.

\end{thebibliography}
\end{document}